\documentclass[11pt,reqno]{amsart}
\usepackage[dvipsnames]{xcolor}
\usepackage{amssymb,amsmath,amsthm,mathptmx}
\usepackage[new]{old-arrows}
\usepackage{hyperref}
\hypersetup{colorlinks=true,linkcolor=BrickRed,citecolor=Green,
  urlcolor=blue,filecolor=red}
\usepackage{amsrefs}
\usepackage[margin=0.9in]{geometry}
\usepackage{parskip}

\newtheorem{theorem}{Theorem}[section]
\newtheorem{lemma}[theorem]{Lemma}
\newtheorem{proposition}[theorem]{Proposition}
\newtheorem{corollary}[theorem]{Corollary}

\theoremstyle{definition}

\theoremstyle{remark}

\numberwithin{equation}{section}

\newcommand{\m}{\mathfrak m}
\newcommand{\n}{\mathfrak n}
\newcommand{\htp}{\operatorname{ht}}
\newcommand{\grade}{\operatorname{grade}}
\newcommand{\depth}{\operatorname{depth}}

\newcommand{\gr}{\operatorname{gr}}

\newcommand{\step}[2]{%
  \par\medskip\noindent
  \textit{Step #1. #2.}\enspace\ignorespaces}

\begin{document}


\title[Generators of prime ideals in regular local rings]
{On the unboundedness of generators of\\prime ideals in regular local rings}

\author{Amit Phogat}
\address{Department of Mathematics, Indian Institute of Technology Gandhinagar,
Gandhinagar, Gujarat, India}
\email{\href{mailto:24310011@iitgn.ac.in}{24310011@iitgn.ac.in},
\href{mailto:amitphogat128@gmail.com}{amitphogat128@gmail.com}}







\hypersetup{
  pdftitle={On the unboundedness of generators of prime ideals in regular local rings},
  pdfauthor={Amit Phogat}
}


\begin{abstract}
We prove that in every regular local ring of dimension at least
three, the minimal numbers of generators of height-two prime
ideals are unbounded. In positive residue characteristic $p$,
we construct, for each power $q=p^s\geq 3$, a height-two
prime ideal minimally generated by the maximal minors of an
explicit $q\times(q-1)$ matrix. Primality is established by
embedding the quotient in a module-finite extension that is
a regular local ring. The construction applies in both equal
and mixed characteristic without any restriction on ramification.
In residue characteristic zero, we deduce the result from
Moh's examples by descent from the completion and localization.
\end{abstract}

\maketitle

\section{Introduction}
Let $(R,\m,k)$ be a Noetherian local ring and write
$\mu_R(I)=\dim_k(I/\m I)$ for the minimal number of generators
of an ideal $I$. Sally \cite[pp.~52--53]{Sally} proved that if
$\dim R\leq 2$, then $\mu_R(P)$ is bounded as $P$ ranges over
the prime ideals of $R$. She asked whether the converse holds.
We answer this question affirmatively for regular local rings.
In fact, we show that in every regular local ring of dimension
at least three, $\mu_R(P)$ is unbounded even when $P$ is
restricted to primes of height two.

For the unboundedness assertion, it suffices to consider
three-dimensional regular local rings. Indeed, one may
localize at a prime ideal of height three and contract the
resulting prime ideals, since localization preserves their
heights and does not increase the minimal number of generators.
In dimension three, every height-one prime ideal is principal
and the maximal ideal requires three generators. Thus,
geometrically, the question is whether the defining ideals
of integral curves in $\operatorname{Spec}R$ can require
arbitrarily many generators.

In 1916, Macaulay \cite[\S34, pp.~36--37]{Macaulay}
constructed irreducible space curves whose defining prime
ideals require arbitrarily many generators. As observed by
Moh \cite[p.~722]{Moh}, Macaulay's construction does not
directly extend to the formal power series setting. Monomial curves provide a natural class of curves that are
analytically irreducible at the origin. Over an arbitrary
field $k$, a construction of Bresinsky \cite{Bresinsky}
shows that the minimal numbers of generators of the defining
ideals of monomial curves in $\mathbb{A}_k^r$ are unbounded
for every $r\geq 4$. In three variables, however, a theorem
of Herzog \cite{Herzog} shows that the defining ideal of a
monomial curve is generated by at most three elements.
The same bound holds in the power series ring by
Lemma~\ref{lem:completion}.

In characteristic zero, Moh \cite{Moh} constructed analytically
irreducible space curves by adding a single higher-order term
to one coordinate of a monomial parametrization. For each odd
positive integer $n$, the corresponding prime ideal $P_n$ in
$k[[x,y,z]]$ requires at least $n$ generators
\cite[Theorem~4.4]{Moh}. In a subsequent paper,
Moh \cite[\S\S2--3]{Moh79} proved that $\mu(P_n)=n+1$
and that $P_n$ is generated by the maximal minors of an
$n\times(n+1)$ matrix. These examples also yield height-two prime ideals in
$k[x,y,z]_{(x,y,z)}$ requiring arbitrarily many generators
and remaining prime upon completion, as observed by Becker
\cite[Lemma~2.1]{Becker}. An iterative procedure for
constructing polynomials that minimally generate Moh's prime
ideals was given by Mehta, Saha, and Sengupta
\cite[Theorem~4.6]{MSS}. Using a different family of
quasi-monomial curves, Gonz\'alez and Planas-Vilanova
\cite[Corollary~7.6]{GPzero} state that every integer
$r\geq3$ occurs as the minimal number of generators of a
prime ideal in any three-dimensional regular local ring
containing a field of characteristic zero.

In every three-dimensional regular local ring, Goto,
O'Carroll, and Planas-Vilanova \cite[Corollary~2.7]{GOP}
constructed a height-two prime ideal minimally generated
by three elements. A height-two prime ideal requiring
four generators was subsequently constructed by
Planas-Vilanova \cite[Lemma~2]{Planas} as the ideal of
maximal minors of a $4\times3$ matrix. Using a similar approach, Gonz\'alez Hern\'andez
\cite[Chapter~2, Theorem~3.1]{GonzalezMSc} constructed
a height-two prime ideal minimally generated by the
maximal minors of a $5\times4$ matrix.

The passage to positive characteristic presents an additional
difficulty. In a remark on Moh's construction, Sally
\cite[pp.~61--62]{Sally} proposed extending his result to
positive characteristic by reduction modulo $p$. She asserted
that the kernel of the reduced parametrization requires at
least as many generators as the original kernel. However,
this need not be the case, as shown by Gonz\'alez and
Planas-Vilanova \cite[Theorems~4.7, 4.11, and 4.14]{GPchar}.
For the homomorphism $k[[x,y,z]]\to k[[t]]$ given by
\[
 x\longmapsto t^6+t^{31},\qquad
 y\longmapsto t^8,\qquad
 z\longmapsto t^{10},
\]
they proved that the kernel requires four generators in
characteristic zero and in characteristic $p\geq5$, three
in characteristic three, and two in characteristic two. 
They raised the problem of finding a family of prime ideals
in $k[[x,y,z]]$ with unbounded minimal numbers of generators
when $k$ has positive characteristic.

Our main result answers this question affirmatively in the
more general setting of regular local rings of dimension at
least three and positive residue characteristic.

\begin{theorem}\label{thm:main}
Let $(R,\m,k)$ be a regular local ring of dimension $d\geq 3$
with $\operatorname{char}(k)=p>0$. For each power $q=p^s\geq 3$,
there exists a height-two prime ideal $P$ of $R$ minimally
generated by the maximal minors of an explicit $q\times(q-1)$
matrix. In particular, $\mu_R(P)=q$.
\end{theorem}
The minimality of the maximal minors follows by passing
to a suitable two-dimensional regular quotient of $R$.
The main difficulty is to prove that $P$ is prime.
To this end, we embed $R/P$ in a module-finite extension
$W$ and show that $W$ is a regular local ring.
The assumption that $q$ is a power of the residue
characteristic is used to establish the locality of $W$. The construction works in both
equal and mixed characteristic without any restriction
on ramification.

In Section~\ref{sec:descent}, we deduce the residue characteristic
zero case from Moh's construction. Since Moh's parametrizations
are defined over $\mathbb{Q}$, we can descend the corresponding
prime ideals from the completion of a three-dimensional regular
local ring without assuming that the ring contains a copy of
its residue field. A localization argument then yields the
result in higher dimensions (Corollary~\ref{cor:all}).

\section{The determinantal construction}
\begin{proof}[Proof of Theorem~\ref{thm:main}]
Choose a regular system of parameters $x,y,z,t_1,\ldots,t_{d-3}$ of $R$. Put $n=q-1$ and let $e_0,\ldots,e_n$ be the standard basis of $R^{n+1}$. Define the $(n+1)\times n$ matrix $M$ having the following columns:
\begin{equation}\label{eq:matrix}
\begin{aligned}
M_j&=ze_{j-1}-ye_j+xe_{j+1} &&(1\leq j<n),\\
M_n&=ze_{n-1}-ye_n+x^2(e_0+e_1).
\end{aligned}
\end{equation}
Set $P=I_n(M)$ and $A=R/P$. Since all entries of $M$
belong to $\m$, we have $P\subseteq\m^n$. In particular,
$A\neq 0$. We shall prove that $P$ is a height-two prime
ideal minimally generated by the $n+1$ maximal minors of
$M$. We achieve this in the following steps:

\step{1}{The generator count and Cohen--Macaulayness}
Let $D_i$ denote the maximal minor of $M$ obtained by
deleting row $i$, where $0\leq i\leq n$. Modulo $x$, the
$j$th column of $M$ is $ze_{j-1}-ye_j$ for $1\leq j\leq n$.
After deleting row $i$, successive expansions along the
first row yield a factor of $z$ at each of the first $i$
steps. The remaining matrix is upper triangular of size
$n-i$ with all diagonal entries equal to $-y$.
Consequently,
\[
 D_i\equiv z^i(-y)^{n-i}\pmod{x},
 \qquad 0\leq i\leq n.
\]
Let $R_0=R/(x,t_1,\ldots,t_{d-3})$. Then $R_0$ is a
two-dimensional regular local ring with maximal ideal
$\m_0=(\bar y,\bar z)$. The preceding calculation gives
$PR_0=\m_0^n$. Since $\gr_{\m_0}(R_0)\cong k[Y,Z]$, we have
$\mu_{R_0}(\m_0^n)=\dim_k(\m_0^n/\m_0^{n+1})=n+1$.
As every generating set of $P$ maps to a generating set of
$\m_0^n$, we have $\mu_R(P)\geq n+1$. On the other hand, $P$
is generated by the $n+1$ maximal minors of $M$. Hence, these
minors minimally generate $P$ and
\begin{equation}\label{eq:mu}
\mu_R(P)=n+1=q.
\end{equation}
Let us now show that $\htp P=2$. Note that the same calculation gives
\begin{equation}\label{eq:slice}
 A/(x,t_1,\ldots,t_{d-3})A\cong R_0/\m_0^n.
\end{equation}
The quotient on the right has length $\sum_{i=0}^{n-1}(i+1)=\binom{q}{2}$. Thus, the ideal generated by $x,t_1,\ldots,t_{d-3}$ in $A$ is primary to its maximal ideal. Since it is generated by $d-2$ elements, Krull's height theorem gives $\dim A\leq d-2$. Since $R$ is Cohen--Macaulay, we have
$\grade_R P=\htp P=\dim R-\dim A\geq 2.$
Hence, the Hilbert--Burch theorem
\cite[Theorem~1.4.17]{BH} yields an exact sequence
\begin{equation}\label{eq:resolution}
0\longrightarrow R^n\xrightarrow{M}R^{n+1}
\xrightarrow{\Delta}R\longrightarrow A\longrightarrow 0,
\end{equation}
where $\Delta$ is the row of signed maximal minors of $M$. This resolution is minimal since all its matrix entries lie in $\m$. Applying the depth lemma  to \eqref{eq:resolution}
yields $\depth_R P\geq d-1$ and $\depth A\geq d-2$.
Since $\dim A\leq d-2$, the ring $A$ is Cohen--Macaulay
of dimension $d-2$ and $\htp P=2$.
By \eqref{eq:slice}, the images
$\bar x,\bar t_1,\ldots,\bar t_{d-3}$ form a system of
parameters of $A$ and hence an $A$-regular sequence.
In particular, $\bar x$ is a nonzerodivisor on $A$,
and the natural map $A\to D:=A[1/\bar x]$ is injective.

\step{2}{A quadratic algebra and a divisibility relation}
For simplicity, we henceforth omit the bars denoting
the images of the parameters. Let $T$ be an indeterminate
over $D$ and consider the polynomials
\[
 g(T)=T^2-\frac yx T+\frac zx,\qquad
 f(T)=T^q-x(1+T).
\]
Set $B=D[T]/(g)$ and let $a$ denote the image of $T$ in $B$.
Division by the monic polynomial $g$ gives a unique
representative of degree at most one for every element of $B$.
In particular, $B$ is free over $D$ with basis $1,a$ and
the natural map $D\to B$ is injective. We therefore have
$A\subseteq D\subseteq B$. 

We claim that $g$ divides $f$ in $D[T]$. Since $B=D[T]/(g)$,
it suffices to show that $f(a)=0$. To this end, consider
the $D$-linear map
\[
 \varphi:D^{n+1}\longrightarrow B,\qquad e_i\longmapsto a^i.
\]
Since $g(a)=0$, we have $xa^2-ya+z=0$. Hence, for
$1\leq j<n$,
\[
 \varphi(M_j)=a^{j-1}(z-ya+xa^2)=0.
\]
We show that $M_n$ is a $D$-linear combination of the
first $n-1$ columns of $M$. Let $N$ be the submatrix of $M$ formed by rows $2,\ldots,n$
and columns $1,\ldots,n-1$. Since $N$ is upper triangular
with all diagonal entries equal to $x$, we have
$\det N=x^{n-1}$, which is a unit in $D$. Thus $N$ is
invertible over $D$. Consequently, there exist
$c_1,\ldots,c_{n-1}\in D$ such that
\[
 M_n-\sum_{j=1}^{n-1}c_jM_j
 =(v_0,v_1,0,\ldots,0)^{\mathrm t}
\]
for some $v_0,v_1\in D$. Replacing the last column of $M$ by this difference
leaves all its maximal minors unchanged. Since
$P=I_n(M)$ and $A=R/P$, these minors vanish in $D$.
Deleting row $1$ and expanding along the last column
gives $v_0\det N=0$, up to sign. Similarly, deleting
row $0$ gives $v_1\det N=0$. Since $\det N$ is a unit,
we obtain $v_0=v_1=0$. Thus, $M_n=\sum_{j=1}^{n-1}c_jM_j$ and it follows that $\varphi(M_n)=0$. Using
$z-ya=-xa^2$ and $q=n+1$, we obtain
\[
\begin{aligned}
0=\varphi(M_n)
 &=za^{n-1}-ya^n+x^2(1+a)\\
 &=a^{n-1}(z-ya)+x^2(1+a)\\
 &=-xa^{n+1}+x^2(1+a)\\
 &=-xf(a).
\end{aligned}
\]
Since $x$ is a unit in $B$, we have $f(a)=0$.
Hence $g$ divides $f$ in $D[T]$, as claimed.

\step{3}{Three identities in $B$} 
Put $b=y/x-a$. Then $a+b=y/x$, and since $g(a)=0$,
we have $ab=\frac yx a-a^2=\frac zx.$
Thus, for an indeterminate $X$ over $B$, we have
$g(X)=(X-a)(X-b)$. By Step~2, we may write
$f=gQ$ for some $Q\in D[T]$. Regarding this identity
as an identity in $B[X]$ and using $f(a)=0$, we obtain
\[
\begin{aligned}
(X-a)(X-b)Q(X)
 &=f(X)-f(a)\\
 &=X^q-a^q-x(X-a)\\
 &=(X-a)\left(
 \sum_{i=0}^{q-1}X^ia^{q-1-i}-x
 \right).
\end{aligned}
\]
Since $X-a$ is monic, multiplication by it is injective on $B[X]$. Cancelling $X-a$ and evaluating at $X=b$, we get
\begin{equation}\label{eq:sum}
\sum_{i=0}^{q-1} b^ia^{q-1-i}=x.
\end{equation}\\
The relation $a^q=x(1+a)$ gives
$a(a^{q-1}-x)=x$. Since $x$ is a unit in $B$, so is $a$.
To express \eqref{eq:sum} in terms of the ratio $b/a$,
put
\[
 h=b/a-1,\qquad C(H)=\sum_{i=0}^{q-1}(1+H)^i,
\]
where $H$ is an indeterminate. Set $c=C(h)$ and $u=1-c$.
Since $b=(1+h)a$, we have $b^ia^{q-1-i}=a^{q-1}(1+h)^i.$
Hence \eqref{eq:sum} becomes $a^{q-1}c=x$.
Multiplying by $a$ and using $a^q=x(1+a)$, we obtain
$x(1+a)c=xa$. Cancelling the unit $x$ gives $(1+a)c=a$.
It follows that $au=c$ and $(1+a)u=1.$
Using these relations together with $b=(1+h)a$, we obtain
\begin{equation}\label{eq:identities}
\begin{aligned}
 c^q&=a^qu^q=x(1+a)u^q=xu^{q-1},\\
 yu&=x(a+b)u=x(2+h)c,\\
 zu^2&=xabu^2=x(1+h)c^2.
\end{aligned}
\end{equation}

\step{4}{The finite local extension}
Let $W=A[h]\subseteq B$. By \eqref{eq:identities},
$h$ satisfies the polynomial
$F(H)=C(H)^q-x(1-C(H))^{q-1}\in A[H]$.
Since $C(H)$ is monic of degree $q-1$, the polynomial
$F(H)$ is monic of degree $q(q-1)$. Thus $h$ is
integral over $A$, and hence $W$ is module-finite
over $A$. In particular, $W$ is Noetherian and
\begin{equation}\label{eq:dimension}
 \dim W=\dim A=d-2.
\end{equation}

Let $\mathfrak N$ be a maximal ideal of $W$.
By integrality, $\mathfrak N\cap A=\m A$.
In particular, $\m W\subseteq\mathfrak N$ and
$\operatorname{char}(W/\mathfrak N)=p$.
By \eqref{eq:identities}, $c^q=xu^{q-1}\in\mathfrak N$,
so $c=C(h)\in\mathfrak N$. Since $q=p^s$, we have
\[
 h^q\equiv (1+h)^q-1=hC(h)\equiv 0
 \pmod{\mathfrak N}.
\]
Thus $h\in\mathfrak N$, whence
$\m W+hW\subseteq\mathfrak N$. Conversely, since $W=A[h]$, every $w\in\mathfrak N$
can be written as $w=r+hv$ with $r\in A$ and $v\in W$.
Then $r=w-hv\in\mathfrak N\cap A=\m A$, so
$w\in\m W+hW$. Consequently, $W$ is local with
maximal ideal
\begin{equation}\label{eq:max}
 \n=\m W+hW=(x,y,z,t_1,\ldots,t_{d-3},h)W.
\end{equation}

\step{5}{Regularity and primality}
Since $c\in\n$ by Step~4, $u=1-c$ is a unit in $W$.
By \eqref{eq:identities}, we have
$x=c^qu^{1-q}\in\n^q$ and $y,z\in xW$.
In particular, $x,y,z\in\n^2$. Thus \eqref{eq:max}
gives $\n=(t_1,\ldots,t_{d-3},h)W+\n^2$.
By Nakayama's lemma,
$\n=(t_1,\ldots,t_{d-3},h)W$.
Hence $\mu_W(\n)\leq d-2=\dim W$ by
\eqref{eq:dimension}. Therefore $W$ is a regular
local ring and, in particular, a domain.
Since $A=R/P\subseteq W$, the ideal $P$ is prime.
Together with Step~1, this completes the proof.
\end{proof}

\section{Unboundedness in regular local rings}\label{sec:descent}

We first explain how Moh's examples descend to a regular local ring containing $\mathbb Q$. The following observation applies over any field.

\begin{lemma}\label{lem:completion}
Let $K$ be a field, let $S=K[X,Y,Z]$, and let
$\varphi:S\to K[T]$ be the $K$-algebra homomorphism
that sends $X,Y,Z$ to $f(T),T^b,g(T)$, respectively,
where $b\geq1$ and $f,g\in TK[T]$.
If $J=\ker\varphi$, then the induced map
\[
 \widehat\varphi:K[[X,Y,Z]]\longrightarrow K[[T]]
\]
has kernel $JK[[X,Y,Z]]$.
\end{lemma}

\begin{proof}
Put $\mathfrak a=(X,Y,Z)S$ and regard $K[T]$ as an
$S$-module via $\varphi$. Since $T^b=\varphi(Y)$,
every monomial $T^n$ can be written as
$T^n=\varphi(Y^q)T^r$, where $n=bq+r$ and $0\leq r<b$.
Thus $K[T]$ is generated as an $S$-module by
$1,T,\ldots,T^{b-1}$. Since $f,g\in TK[T]$, we have
$(T^b)\subseteq\mathfrak a K[T]\subseteq(T)$.
Taking powers gives $ (T^{bj})\subseteq\mathfrak a^jK[T]\subseteq(T^j)$ for every $j\geq1.$
Thus the $\mathfrak a$-adic and $(T)$-adic filtrations
on $K[T]$ are cofinal and hence define the same topology.
Consequently, the $\mathfrak a$-adic completion of
$K[T]$ is $K[[T]]$.

Let $B=\operatorname{im}\varphi$. Factoring $\varphi$
through $B$, we obtain two short exact sequences of
finitely generated $S$-modules
\[
\begin{aligned}
 0&\longrightarrow J\longrightarrow S
 \longrightarrow B\longrightarrow0,\\
 0&\longrightarrow B\longrightarrow K[T]
 \longrightarrow K[T]/B\longrightarrow0.
\end{aligned}
\]
Since $S$ is Noetherian, $\mathfrak a$-adic completion
is exact on finitely generated $S$-modules. Completing
the first sequence gives
$\ker(\widehat S\to\widehat B)=\widehat J$, while
completing the second shows that the natural map
$\widehat B\to K[[T]]$ is injective. Since
$\widehat\varphi$ is the composition of these two maps,
we obtain $\ker\widehat\varphi=\widehat J$.
Finally, the natural isomorphism
$\widehat J\cong J\otimes_S\widehat S$ identifies
$\widehat J$ with $J\widehat S$. As
$\widehat S=K[[X,Y,Z]]$, the assertion follows.
\end{proof}

\begin{proposition}\label{prop:zero}
Let $(A,\m,K)$ be a three-dimensional regular local ring
containing $\mathbb Q$. The minimal numbers of generators
of its height-two prime ideals are unbounded.
\end{proposition}

\begin{proof}
Choose a regular system of parameters $x,y,z$ of $A$.
By Cohen's structure theorem, there exists an isomorphism
$\Phi:K[[X,Y,Z]]\to\widehat A$ sending $X,Y,Z$ to
$x,y,z$, respectively. Since $\Phi$ respects the prime
field $\mathbb Q$, we have $\Phi(F)=F(x,y,z)\in A$
for every $F\in\mathbb Q[X,Y,Z]$. For each odd integer $r\geq5$, put $m=(r+1)/2$ and
choose an integer $\lambda>r(r+1)m$ with
$\gcd(\lambda,m)=1$. Let $J_r$ be the kernel of the
homomorphism $\mathbb Q[X,Y,Z]\to\mathbb Q[T]$ given by
\[
 X\longmapsto T^{rm}(1+T^\lambda),\qquad
 Y\longmapsto T^{(r+1)m},\qquad
 Z\longmapsto T^{(r+2)m}.
\]
By flatness of $K$ over $\mathbb Q$, the kernel of the
corresponding homomorphism $K[X,Y,Z]\to K[T]$ is
$J_rK[X,Y,Z]$. Hence, by Lemma~\ref{lem:completion},
the kernel $P_r$ of the induced homomorphism
$K[[X,Y,Z]]\to K[[T]]$ is $J_rK[[X,Y,Z]]$. Let $Q_r=\Phi(P_r)$ and $\mathfrak p_r=Q_r\cap A$.
Since $P_r$ is prime, so are $Q_r$ and $\mathfrak p_r$.
As $P_r$ is generated by polynomials with rational
coefficients, $Q_r$ is extended from $A$. Hence
$\mathfrak p_r\widehat A=Q_r$. It follows from
Moh's theorem \cite[Theorem~4.4]{Moh} that $ \mu_A(\mathfrak p_r)\geq\mu_{\widehat A}(Q_r)
 =\mu_{K[[X,Y,Z]]}(P_r)\geq r.$
Since every height-one prime of $A$ is principal and
$\mu_A(\m)=3$, we have $\htp\mathfrak p_r=2$.
As $r$ can be arbitrarily large, the assertion follows.
\end{proof}
\begin{corollary}\label{cor:all}
Let $R$ be a Noetherian regular local ring. If $\dim R\geq3$, the numbers $\mu_R(P)$ are unbounded as $P$ ranges over the height-two prime ideals of $R$. Consequently, the minimal numbers of generators of all prime ideals of $R$ are uniformly bounded if and only if $\dim R\leq2$.
\end{corollary}
\begin{proof}
Suppose $\dim R\geq3$. In positive residue characteristic the assertion follows from Theorem~\ref{thm:main} by letting $s$ tend to infinity. In residue characteristic zero every nonzero integer is a unit in $R$, so $\mathbb Q\subseteq R$. Let $\mathfrak q$ be generated by three members of a regular system of parameters. The quotient $R/\mathfrak q$ is regular local of dimension $\dim R-3$, so $\mathfrak q$ is prime of height three. Then $R_{\mathfrak q}$ is a three-dimensional regular local ring containing $\mathbb Q$.

Given $N\geq1$, Proposition~\ref{prop:zero} gives a height-two prime $\mathfrak p$ of $R_{\mathfrak q}$ with $\mu_{R_{\mathfrak q}}(\mathfrak p)\geq N$. Set $P=\mathfrak p\cap R$. Since every prime contained in $P$ is contained in $\mathfrak q$, localization preserves all chains of primes below $P$ and hence its height. Thus $\htp P=2$, and
\[
 \mu_R(P)\geq\mu_{R_{\mathfrak q}}(PR_{\mathfrak q})
 =\mu_{R_{\mathfrak q}}(\mathfrak p)\geq N.
\]
Finally, if $\dim R\leq2$, the only height-zero prime is $(0)$, every height-one prime is principal by factoriality, and any height-two prime is the maximal ideal of a two-dimensional regular local ring. Hence $\mu_R(P)\leq\dim R$ for every prime $P$.
\end{proof}

\section*{Acknowledgements}
The author thanks Indranath Sengupta and Sudeshna Roy for their
encouragement and support.

\section*{AI disclosure}
The author used OpenAI's ChatGPT (GPT-6.2) for
mathematical exploration, literature searches, and
improving the exposition of the manuscript.
The author takes full responsibility for the
mathematical content and presentation of this work.

\end{document}